\documentclass[11pt]{amsart}
\usepackage{amsmath,amssymb,amsthm,mathtools,tikz}
\usepackage[hidelinks]{hyperref}
\newtheorem{theorem}{Theorem}[section]

\newtheorem{lemma}[theorem]{Lemma}

\newtheorem{corollary}[theorem]{Corollary}
\theoremstyle{definition}
\newtheorem{definition}[theorem]{Definition}

\newcommand{\kk}{\Bbbk}
\newcommand{\R}{\mathcal R}

\DeclareMathOperator{\reg}{reg}
\DeclareMathOperator{\mat}{mat}

\DeclareMathOperator{\depthop}{depth}

\DeclareMathOperator{\relintop}{relint}
\DeclareMathOperator{\df}{def}

\title[Regularity of Rees algebras of edge ideals]{Regularity of Rees algebras of edge ideals via normalization}
\author{Tran Quang Hoa}
\address{University of Education, Hue University, 34 Le Loi, Hue City, Vietnam}
\email{tranquanghoa@dhsphue.edu.vn; tranquanghoa@hueuni.edu.vn}
\author{Cao Huy Linh}
\address{University of Education, Hue University, 34 Le Loi, Hue City, Vietnam}
\email{caohuylinh@hueuni.edu.vn}
\author{Thanh Vu}
\address{Institute of Mathematics, VAST, 18 Hoang Quoc Viet, Hanoi, Vietnam}
\email{vuqthanh@gmail.com}
\date{}
\begin{document}
\raggedbottom

\begin{abstract}
Let $G$ be a finite simple graph with at least two edges, and let $\mathcal{R}(G)$ be the Rees algebra of its edge ideal, endowed with
the standard grading in which its minimal algebra generators have degree one. We prove that the regularity of the normalization of
$\mathcal{R}(G)$ is equal to $\lceil \nu_f(G) \rceil$, where $\nu_f(G)$ denotes the fractional matching number of $G$. We also
show that $\reg A \geq \reg \overline{A}$ for every standard graded affine semigroup domain $A$, where
$\overline{A}$ denotes its normalization and the regularities are computed over a fixed standard graded polynomial presentation of
$A$. As a consequence, the regularity of $\mathcal{R}(G)$ is bounded below by the matching number of $G$, thereby confirming a conjecture of Herzog and Hibi.
\end{abstract}

\maketitle

\section{Introduction}

Let $G$ be a finite simple graph on the vertex set $V(G)$ with edge set
$E(G)$, and let $S=\kk[x_v:v\in V(G)]$ be the polynomial ring over a
field $\kk$. The edge ideal of $G$ is the monomial ideal
$I(G)=(x_ux_v:uv\in E(G))$ of $S$. We denote by $\mathcal{R}(G)$ the
Rees algebra of $I(G)$, namely,
\[
 \mathcal{R}(G)=\bigoplus_{s\geq0} I(G)^st^s.
\]
We regard $\mathcal{R}(G)$ as a standard graded $\kk$-algebra, with
each of its minimal algebra generators in degree one.

Let $G^*$ be the cone graph over $G$, that is, the graph obtained from
$G$ by adding a new vertex $z$ and joining $z$ to every vertex of $G$.
We call $z$ the apex of $G^*$. As observed in \cite{HH}, the Rees
algebra of $I(G)$ may be viewed as the edge ring of $G^*$. More
precisely, we have
\[
 \mathcal{R}(G)\cong\kk[G^*]
 =\kk[x_ux_v:uv\in E(G),\ zx_v:v\in V(G)]. \]
We will use this identification throughout the paper. 

We denote by $\mat(G)$ the matching number of $G$,
that is, the maximum cardinality of a matching in $G$. Assume that
$G$ has at least two edges. When $G$ is bipartite, Cid-Ruiz
\cite[Theorem 4.2]{CR} proved that
$\reg\mathcal{R}(G)=\mat(G)$.
When $\mathcal{R}(G)$ is normal, Herzog and Hibi
\cite[Theorem 2.2]{HH} proved that
\[
 \mat(G)\leq\reg\mathcal{R}(G)
 \leq\mat(G)+1.
\]
Moreover, Hoa, Linh, and Vu \cite[Theorem 1.2]{HLV} proved that,
in this case,
$\reg\mathcal{R}(G)=\mat(G)$
if and only if $G$ is a Tutte--Berge graph. See
Section~\ref{sec:matching} for more details on Tutte--Berge graphs.

In \cite{HH}, Herzog and Hibi conjectured that the inequality
\[
 \mat(G)\leq\reg\mathcal{R}(G)
\]
holds for every finite simple graph $G$ with at least two edges.
In this work, we confirm this conjecture. Our approach relies on
studying the regularity of the normalization of $\mathcal{R}(G)$.
In fact, we obtain a precise formula for this regularity in terms
of the fractional matching number of $G$.

Throughout the paper, whenever $A$ is a standard graded affine
semigroup ring, we regard $A$, its normalization, and their quotient
as graded modules over a fixed standard graded polynomial
presentation $P\twoheadrightarrow A$. All depth and regularity
invariants of these modules are computed over this polynomial ring.
For $\mathcal{R}(G)$, we use its minimal polynomial presentation.

Recall that the fractional matching number of $G$ is defined by
\[
 \nu_f(G)=\max\left\{\sum_{e\in E(G)}\lambda_e:
 \lambda_e\geq0\text{ for all }e,\quad
 \sum_{e\ni v}\lambda_e\leq1\text{ for all }v\in V(G)\right\},
\]
see \cite[Chapter 2]{SU}. Our first main result is the following.

\begin{theorem}\label{thm:matching}
Let $G$ be a finite simple graph with at least two edges, and let
$\overline{\mathcal{R}(G)}$ denote the normalization of
$\mathcal{R}(G)$. Then
\[
 \reg\overline{\mathcal{R}(G)}
 =\lceil\nu_f(G)\rceil.
\]
In particular,
$\reg\overline{\mathcal{R}(G)}
=\mat(G)$ if and only if $G$ is a
Tutte--Berge graph.
\end{theorem}

The main ingredients in the proof of Theorem~\ref{thm:matching}
are the descriptions of the edge polytope of a graph and the
normalization of its edge ring due to Ohsugi and Hibi \cite{OH},
the Danilov--Stanley theorem on the canonical module of a normal
toric ring, and a formula for the fractional matching number in
terms of independent sets.

We next establish a general relationship between the regularity
and depth of an affine semigroup ring and those of its normalization.
This result will allow us to pass from the regularity of
$\overline{\mathcal{R}(G)}$ to a lower bound for the regularity of
$\mathcal{R}(G)$.

\begin{theorem}\label{thm:normalization}
Let $A=\kk[\Gamma]$ be a standard graded affine semigroup domain
of dimension $r\geq1$, and let $\overline{A}$ be its normalization.
If $Q=\overline{A}/A\neq0$, then
\[
 \reg A
 =\max\{\reg\overline{A},
          \reg Q+1\},
 \qquad
 \depthop A=\depthop Q+1.
\]
In particular,
\[
 \reg A\geq\reg\overline{A}.
\]
\end{theorem}

The paper is organized as follows. In
Section~\ref{sec:affine_semigroups}, we recall the notion of
affine semigroup rings and their normalizations and prove
Theorem~\ref{thm:normalization}. In
Section~\ref{sec:matching}, we study matchings and fractional
matchings and give a characterization of Tutte--Berge graphs
in terms of fractional matching. In Section~\ref{sec:reg},
we prove Theorem~\ref{thm:matching}. In Section~\ref{sec:equality},
we discuss the problem of characterizing the graphs for which
$\reg\R(G)=\mat(G)$.

\section{Affine semigroup rings and their normalizations}
\label{sec:affine_semigroups}

For each standard graded affine semigroup ring $A$ considered in
this section, fix a standard graded polynomial presentation
$P=\kk[y_1,\ldots,y_n]\twoheadrightarrow A$, and set
$\mathfrak m=(y_1,\ldots,y_n)$. We regard $A$, its normalization
$\overline A$, and the quotient $\overline A/A$ as graded
$P$-modules via this presentation. Throughout this section, depth
and Castelnuovo--Mumford regularity are computed over $P$.
For a finitely generated graded $P$-module $M$, these invariants
can equivalently be defined in terms of local cohomology as follows.
\begin{align*}
\depthop(M)
&=
\min\{i\geq 0\mid H_{\mathfrak m}^i(M)\neq 0\},\\
\reg(M)
&=
\max\{i+j\mid H_{\mathfrak m}^i(M)_j\neq 0\}.
\end{align*}
We also write
$\operatorname{end}M=\sup\{j\in\mathbb Z:M_j\neq0\}$ for the
largest degree in which a graded module $M$ is nonzero. 

We now recall the notion of affine semigroup rings.
We refer to \cite[Section 6]{BH} for more details. Let $\Gamma\subseteq\mathbb N^d$ be a finitely generated additive
subsemigroup containing $0$. Its semigroup ring is
\[
 A=\kk[\Gamma]
 =\kk[x^{\mathbf a}\mid\mathbf a\in\Gamma]
 \subseteq\kk[x_1,\ldots,x_d],
\]
where $x^{\mathbf a}=x_1^{a_1}\cdots x_d^{a_d}$. Denote by $\mathbb Z\Gamma$ the group generated by $\Gamma$. We say that $\Gamma$ is homogeneous if there exists a group
homomorphism
\[
 \deg:\mathbb Z\Gamma\longrightarrow\mathbb Z
\]
such that every minimal generator of $\Gamma$ has degree one.
In this case, $\kk[\Gamma]$ is a standard graded algebra, with
\[
 \deg(x^{\mathbf a})=\deg(\mathbf a).
\]
In particular, a standard graded affine semigroup ring is an
affine semigroup ring generated by finitely many monomials of
degree one.

The normalization of an affine semigroup ring is again an affine
semigroup ring. More precisely, if $\operatorname{cone}(\Gamma)$
denotes the rational polyhedral cone generated by $\Gamma$, then
the normalization of $A$ is
\[
 \overline A=\kk[\overline\Gamma],
 \qquad
 \overline\Gamma
 =\operatorname{cone}(\Gamma)\cap\mathbb Z\Gamma.
\]
If $\Gamma$ is homogeneous, the same grading extends to
$\overline\Gamma$, since the degree homomorphism is defined
on $\mathbb Z\Gamma$. Thus, $\overline A$ is a positively graded
finite $A$-module, and hence a finitely generated graded
$P$-module. In general, $\overline A$ need not be standard graded
as a $\kk$-algebra.

\begin{proof}[Proof of Theorem~\ref{thm:normalization}] If $Q=0$, then $A=\overline A$ and the asserted inequality is
immediate. We may therefore assume that $Q\neq0$.
Let $r=\dim A$. By the description of the normalization above,
$\overline A=\kk[\overline\Gamma]$ is a normal affine semigroup
ring. By Hochster's theorem \cite{Hochster}, $\overline A$ is
Cohen--Macaulay. In particular,
\[
 \dim\overline A=\depthop\overline A=r.
\]
Since $A\subseteq\overline A$ is a finite birational extension,
the quotient $Q=\overline A/A$ is a torsion $A$-module.
Consequently,
\[
 \dim Q\leq r-1.
\]
It follows that
\[
 H^i_{\mathfrak m}(\overline A)=0
 \quad\text{for }i<r,
 \qquad
 H^i_{\mathfrak m}(Q)=0
 \quad\text{for }i\geq r.
\]
Moreover, since $A$ and $\overline A$ are domains,
$H^0_{\mathfrak m}(A)=H^0_{\mathfrak m}(\overline A)=0$.

Consider the long exact sequence of local cohomology associated
to
\[
 0\longrightarrow A\longrightarrow\overline A
 \longrightarrow Q\longrightarrow0.
\]
The preceding vanishing gives
\[
 H^i_{\mathfrak m}(A)
 \cong H^{i-1}_{\mathfrak m}(Q)
 \qquad (1\leq i<r),
\]
and, at the top, an exact sequence
\[
 0\longrightarrow H^{r-1}_{\mathfrak m}(Q)
 \longrightarrow H^r_{\mathfrak m}(A)
 \longrightarrow H^r_{\mathfrak m}(\overline A)
 \longrightarrow0.
\]
Since $Q\neq0$ and $\dim Q\leq r-1$, these isomorphisms and the
top exact sequence show that
$\depthop A=\depthop Q+1$. They also show, degree by degree, that
\[
 \operatorname{end}H^r_{\mathfrak m}(A)
 =
 \max\{\operatorname{end}H^{r-1}_{\mathfrak m}(Q),
       \operatorname{end}H^r_{\mathfrak m}(\overline A)\}.
\]
Together with the isomorphisms for $i<r$ and the vanishing
$H^i_{\mathfrak m}(Q)=0$ for $i\geq r$, this yields
\[
 \reg A=\max\{\reg Q+1,\reg\overline A\}.
\]
This proves the theorem.
\end{proof}

\begin{lemma}\label{lem:regnormalization}
Let $A=\kk[\Gamma]$ be a standard graded affine semigroup domain
of dimension $r\geq1$, and let $\overline A$ be its normalization.
Set
\[
 \mathcal C=\mathbb R_{\geq0}\Gamma
 \quad\text{and}\quad
 g_0=\min\{\deg(\mathbf a):
 \mathbf a\in\mathbb Z\Gamma\cap\relintop(\mathcal C)\},
\]
where $\deg:\mathbb Z\Gamma\to\mathbb Z$ is the grading homomorphism,
and the relative interior is taken with respect to the real span
of $\Gamma$. Then
\[
 \reg\overline A=r-g_0.
\]
\end{lemma}

\begin{proof}
We have
\[
 \overline A
 =\kk[\mathbb Z\Gamma\cap\mathcal C],
\]
where the grading is induced by the extension of the grading
of $\Gamma$ to $\mathbb Z\Gamma$. By Hochster's theorem
\cite{Hochster}, $\overline A$ is Cohen--Macaulay of dimension
$r$.

By the Danilov--Stanley theorem
\cite[Theorem 6.3.5]{BH}, the canonical module of $\overline A$
is the monomial ideal generated by
\[
 x^{\mathbf a},
 \qquad
 \mathbf a\in\mathbb Z\Gamma\cap\relintop(\mathcal C).
\]
Thus, the initial degree of $\omega_{\overline A}$ is $g_0$.
Graded local duality, applied over the fixed polynomial
presentation $P$, gives
\[
 \operatorname{end}H^r_{\mathfrak m}(\overline A)=-g_0,
\]
where $\mathfrak m$ is the irrelevant maximal ideal of $P$.
Since $\overline A$ is Cohen--Macaulay of dimension $r$,
\[
 \reg\overline A
 =\operatorname{end}H^r_{\mathfrak m}(\overline A)+r
 =r-g_0.
\]
The conclusion follows.
\end{proof}

\section{Matchings, fractional matchings, and Tutte--Berge graphs}
\label{sec:matching}

In this section, we recall the definitions of matchings and
Tutte--Berge graphs. We then prove that
$\nu_f(G)=\mat(G)$ if and only if $G$ is a
Tutte--Berge graph.

\begin{definition}
Let $G$ be a simple graph. A collection $M$ of edges of $G$ is
called a \emph{matching} if no two edges in $M$ share a vertex.
\end{definition}

The matching number $\mat(G)$ is the maximum cardinality of a matching of $G$.
Equivalently, it is equal to
\[
\max\left\{\sum_{e\in E(G)}\lambda_e \;\middle|\; \lambda_e\in\mathbb{Z}_{\ge 0}\text{ for all }e,\ \sum_{e\ni v}\lambda_e\le 1\text{ for all }v\in V(G)\right\}.
\]
Thus, the fractional matching number $\nu_f(G)$ is obtained
by relaxing the integrality constraints in this optimization
problem. In particular,
$\mat(G)\leq\nu_f(G)$.

We now show that equality holds if and only if $G$ is a
Tutte--Berge graph. We recall the definition of a
Tutte--Berge graph from \cite{HLV}.

\begin{definition}\label{def:TB}
A graph $G$ is called a \emph{Tutte--Berge graph} if there
exists an independent set $T$ of $G$ such that
\[
 |T|=|N_G(T)|+|V(G)|-2\mat(G).
\]
\end{definition}

\begin{definition}\label{def:def}
For a graph $G$, we define
\[
 \df(G)=\max\{|T|-|N_G(T)|:
 T\text{ is an independent set of }G\}.
\]
\end{definition}

Note that $\df(G)\geq0$, since the empty set is an independent
set. The following lemma is a version of the fractional Berge
formula \cite[Theorem 2.2.6]{SU}. For the convenience of the
reader, we include a proof.

\begin{lemma}\label{lem:fractional-deficiency}
Let $G$ be a graph on $n$ vertices. Then
\[
 2\nu_f(G)=n-\df(G)
 \qquad\text{and}\qquad
 \df(G)\leq n-2\mat(G).
\]
In particular, $2\nu_f(G)$ is an integer, and $G$ is
Tutte--Berge if and only if
$\nu_f(G)=\mat(G)$.
\end{lemma}

\begin{proof}
By linear programming duality, $\nu_f(G)$ is the minimum of
$\sum_{v\in V(G)}c_v$ over all fractional vertex covers of $G$,
that is, all vectors $(c_v)_{v\in V(G)}$ satisfying
\[
 0\leq c_v\leq1\text{ for all }v\in V(G),
 \qquad c_u+c_v\geq1\text{ for all }uv\in E(G).
\]
By the half-integrality theorem of Nemhauser and Trotter
\cite{NT}, there is an optimal fractional vertex cover
$c^*=(c_v^*)_{v\in V(G)}$ whose coordinates belong to
$\{0,\frac12,1\}$.

Let $T=\{v\in V(G):c_v^*=0\}$. Then $T$ is an independent set,
and $c_v^*=1$ for every $v\in N_G(T)$. Therefore,
\[
\begin{aligned}
 2\nu_f(G) =2\sum_{v\in V(G)}c_v^* \geq n-|T|+|N_G(T)| \geq n-\df(G).
\end{aligned}
\]

Conversely, let $T$ be an independent set such that
$|T|-|N_G(T)|=\df(G)$. Define
\[
 c_v=
 \begin{cases}
 0 & \text{if }v\in T,\\
 1 & \text{if }v\in N_G(T),\\
 \frac12 & \text{otherwise}.
 \end{cases}
\]
Since $T$ is independent, $(c_v)$ is a fractional vertex
cover of $G$. Hence,
\[
 2\nu_f(G)\leq 2\sum_{v\in V(G)}c_v
 =n-|T|+|N_G(T)|
 =n-\df(G).
\]
This proves that
\[
 2\nu_f(G)=n-\df(G).
\]
In particular, $2\nu_f(G)$ is an integer.

Finally, let $M$ be a maximum matching of $G$ and let $T$
be an independent set. Each edge of $M$ incident to a
vertex of $T$ has exactly one endpoint in $T$ and the
other in $N_G(T)$. Since the edges of $M$ are pairwise
disjoint, we have
\[
 |T\cap V(M)|\leq |N_G(T)|.
\]
Moreover, every vertex in $T\setminus V(M)$ is uncovered
by $M$. Since $M$ has $\mat(G)$ edges,
\[
 |T\setminus V(M)|
 \leq n-2\mat(G).
\]
It follows that
\[
\begin{aligned}
 |T|
 &=|T\cap V(M)|+|T\setminus V(M)|\\
 &\leq |N_G(T)|+n-2\mat(G).
\end{aligned}
\]
Taking the maximum over all independent sets $T$, we obtain
\[
 \df(G)\leq n-2\mat(G).
\]
Consequently,
\[
 2\big(\nu_f(G)-\mat(G)\big)
 =n-2\mat(G)-\df(G)\geq0.
\]
Thus, $\nu_f(G)=\mat(G)$ if and only if
$\df(G)=n-2\mat(G)$, which, by
Definition~\ref{def:TB}, is equivalent to $G$ being
Tutte--Berge.
\end{proof}

\section{The edge cone of the cone graph}\label{sec:reg}

In this section, we prove Theorem~\ref{thm:matching}. By
Lemma~\ref{lem:regnormalization}, it is enough to determine the
least degree of a lattice point in the relative interior of the
edge cone of $G^*$. We use the description of the edge cone due
to Ohsugi and Hibi \cite{OH}.

Let $G$ be a graph with at least one edge. For an edge $uv$ of
$G^*$, set $\rho(uv)=\mathbf e_u+\mathbf e_v$, where
$\{\mathbf e_v:v\in V(G^*)\}$ is the standard basis of
$\mathbb R^{V(G^*)}$. The cone generated by these vectors is
called the \emph{edge cone} of $G^*$. Since $G^*$ is connected
and contains a triangle, Proposition~1.3 of \cite{OH} implies
that this cone has dimension $|V(G)|+1$. Moreover, since $G^*$
is connected and nonbipartite, the lattice generated by the
vectors $\rho(uv)$ is
\[
 L_{G^*}
 =
 \left\{\boldsymbol\beta\in\mathbb Z^{V(G^*)}:
 \sum_{v\in V(G^*)}\beta_v\text{ is even}\right\};
\]
see \cite[p.~426]{OH}. Accordingly, the degree of a lattice
point $\boldsymbol\beta$ in this cone is
\[
 \deg(\boldsymbol\beta)
 =\frac12\sum_{v\in V(G^*)}\beta_v.
\]

By the facet description of Ohsugi and Hibi
\cite[Theorem~1.7(a)]{OH}, and since $G^*$ has no isolated vertices,
every point in the interior of its edge cone has positive
coordinates. For a nonempty independent set $T$ of $G^*$, the
inequality
\[
 \sum_{v\in T}\beta_v
 \leq
 \sum_{v\in N_{G^*}(T)}\beta_v
\]
holds throughout the edge cone. The facet description shows
that a vector $\boldsymbol\beta$ with positive coordinates is
in the interior if and only if all these inequalities are
strict. For every nonempty independent set $T$ of $G$, we also have
\begin{equation}\label{eq:apex-neighbor}
 N_{G^*}(T)=N_G(T)\cup\{z\}.
\end{equation}

\begin{lemma}\label{lem:least-degree}
Let $G$ be a graph on $n$ vertices with at least two edges, and
let $g_0$ be the least degree of a lattice point in the interior
of the edge cone of $G^*$. Then
\[
 g_0=\left\lceil\frac{n+\df(G)+1}{2}\right\rceil .
\]
\end{lemma}

\begin{proof}
Write $\delta=\df(G)$ and $m=\mat(G)$. Let
$\boldsymbol\beta$ be an interior lattice point of degree $g$.
Since its coordinates are positive integers, we have
$\beta_v\geq1$ for every $v\in V(G^*)$.

We first prove the lower bound. Choose an independent set $T$
of $G$ such that
$|T|-|N_G(T)|=\delta$. If $T=\emptyset$, then $\delta=0$ and
the positivity of the $n+1$ coordinates gives
$2g\geq n+1=n+\delta+1$. Suppose that $T\neq\emptyset$.
By the interior-point criterion and \eqref{eq:apex-neighbor},
\[
 \beta_z+\sum_{v\in N_G(T)}\beta_v
 \geq
 \sum_{v\in T}\beta_v+1.
\]
There are $n-|T|-|N_G(T)|$ vertices of $G$ outside
$T\cup N_G(T)$. Using the positivity of their coordinates,
we obtain
\[
\begin{aligned}
 2g
 &=\beta_z+\sum_{v\in V(G)}\beta_v\\
 &\geq
 \sum_{v\in T}\beta_v+
 \left(\sum_{v\in T}\beta_v+1\right)
 +n-|T|-|N_G(T)|\\
 &\geq n+|T|-|N_G(T)|+1\\
 &=n+\delta+1.
\end{aligned}
\]
Thus
\[
 g_0\geq\left\lceil\frac{n+\delta+1}{2}\right\rceil.
\]

We now construct an interior lattice point attaining this
bound. First, suppose that $m\geq2$. Let $h$ be the smallest
integer such that $h>\delta$ and $h\equiv n\pmod 2$. By
Lemma~\ref{lem:fractional-deficiency},
\[
 \delta\leq n-2m\leq n-4,
\]
so $h\leq\delta+2\leq n-2$. Define
$\boldsymbol\beta$ by
\[
 \beta_z=h,\qquad \beta_v=1
 \quad\text{for every }v\in V(G).
\]
Its coordinate sum is even. For $T=\{z\}$, the required strict
inequality is $h<n$, which holds. For any nonempty independent
set $T$ of $G$, we have
\[
 \sum_{v\in T}\beta_v=|T|
 <h+|N_G(T)|
 =\beta_z+\sum_{v\in N_G(T)}\beta_v,
\]
because $|T|-|N_G(T)|\leq\delta<h$. Hence
$\boldsymbol\beta$ is an interior lattice point. Its degree is
\[
 \frac{n+h}{2}
 =\left\lceil\frac{n+\delta+1}{2}\right\rceil.
\]

It remains to consider the case $m=1$. Since $G$ has at least
two edges, its nontrivial component is either a star with at
least two leaves or a triangle; $G$ may also have isolated
vertices.

Suppose first that this component is a star with $k\geq2$
leaves and that $G$ has $l$ isolated vertices. Then
$n=k+l+1$ and $\delta=n-2$, attained by the set consisting of
all leaves and all isolated vertices. Let $c$ be the center of
the star, and define
\[
 \beta_z=n-1,\qquad \beta_c=2,\qquad
 \beta_v=1\quad\text{for all }v\in V(G)\setminus\{c\}.
\]
The coordinate sum is $2n$, so the degree is $n$, which is
the desired value. The strict inequality for $T=\{z\}$ is
$n-1<n+1=\sum_{v\in V(G)}\beta_v$. For a nonempty independent
set $T\subseteq V(G)$, if $c\in T$, then $T$ contains no
leaves and
\[
 \sum_{v\in T}\beta_v\leq l+2
 <2k+l
 =\beta_z+\sum_{v\in N_G(T)}\beta_v.
\]
If $c\notin T$ and $T$ contains a leaf, then
$\sum_{v\in T}\beta_v\leq n-1<n+1$, while the sum over
$N_{G^*}(T)$ is at least $\beta_z+\beta_c=n+1$.
Finally, if $T$ consists only of isolated vertices, then
$\sum_{v\in T}\beta_v\leq l<n-1=\beta_z$. Thus all the
required inequalities are strict.

Suppose next that the nontrivial component is a triangle and
that $G$ has $l$ isolated vertices. Then $n=l+3$ and
$\delta=l$, attained by the set of all isolated vertices. Set
\[
 \beta_z=l+1,\qquad
 \beta_v=1\quad\text{for every }v\in V(G).
\]
The coordinate sum is $2l+4$, so the degree is $l+2$, again
the desired value. The inequality for $T=\{z\}$ is strict
because $l+1<l+3$. If $T$ is a nonempty independent subset of
$V(G)$ containing no triangle vertex, then
\[
 \sum_{v\in T}\beta_v\leq l<l+1=\beta_z.
\]
If $T$ contains a triangle vertex, it contains at most one,
and its neighborhood contains $z$ and the other two triangle
vertices. Hence
\[
 \sum_{v\in T}\beta_v\leq l+1<l+3
 =\beta_z+\sum_{v\in N_G(T)}\beta_v.
\]
Thus $\boldsymbol\beta$ is an interior lattice point in this
case as well. This completes the proof.
\end{proof}

We are now ready to prove Theorem~\ref{thm:matching}.

\begin{proof}[Proof of Theorem~\ref{thm:matching}]
Let $n=|V(G)|$. Since the edge cone of $G^*$ has dimension
$n+1$, we have $\dim\mathcal R(G)=n+1$. By
Lemma~\ref{lem:regnormalization}, Lemma~\ref{lem:least-degree},
and Lemma~\ref{lem:fractional-deficiency}, we obtain
\[
\begin{aligned}
 \reg\overline{\mathcal R(G)} =n+1-\left\lceil\frac{n+\df(G)+1}{2}\right\rceil =\left\lceil\frac{n-\df(G)}{2}\right\rceil =\lceil\nu_f(G)\rceil.
\end{aligned}
\]
Since $\mat(G)\leq\nu_f(G)$ and $\mat(G)$ is an integer,
$\reg\overline{\mathcal R(G)}=\mat(G)$ if and only if
$\nu_f(G)=\mat(G)$. By
Lemma~\ref{lem:fractional-deficiency}, this is equivalent to
$G$ being a Tutte--Berge graph.
\end{proof}

\begin{corollary}
Let $G$ be a simple graph with at least two edges. Then
\[
\reg \R(G) \ge \mat(G).
\]
\end{corollary}
\begin{proof}
By Theorem~\ref{thm:matching} and Theorem~\ref{thm:normalization}, we have
\[
\reg \R(G) \ge \reg \overline{\R(G)} = \lceil \nu_f(G) \rceil.
\]
Since $\nu_f(G) \ge \mat(G)$, the conclusion follows.
\end{proof}

\section{The equality problem}\label{sec:equality}

A natural problem is to characterize the graphs $G$ with at least
two edges for which $\reg\R(G)=\mat(G)$. In view of
\cite[Corollary 4.3]{HLV2}, we focus on connected graphs.
It follows from Theorems~\ref{thm:matching} and~\ref{thm:normalization}
that $G$ must be a Tutte--Berge graph. If $\R(G)$ is normal,
this condition is also sufficient. In the nonnormal case, however,
one needs the additional condition
\[
 \reg\big(\overline{\R(G)}/\R(G)\big)\leq\mat(G)-1.
\]
It is not clear how to express this condition in purely combinatorial
terms.

The regularities of the Rees algebras of the graphs in
Figure~\ref{fig:equality} can be verified using \textsc{Macaulay2} \cite{M2}.
All five graphs have perfect matchings, and in each graph the two triangles are the only odd cycles and
are disjoint with no edge joining them. In particular, all these
graphs are Tutte--Berge, and their Rees algebras are nonnormal
by the odd cycle condition of Ohsugi and Hibi \cite{OH}.

\begin{figure}[htbp]
\centering
\begingroup
\tikzset{
  egvertex/.style={circle,fill=black,inner sep=1.35pt},
  egedge/.style={line width=0.55pt},
  egmatch/.style={line width=1.25pt}
}
\newcommand{\egtriangles}{%
  \coordinate (a) at (-1.45,0);
  \coordinate (b) at (-2.6,.65);
  \coordinate (c) at (-2.6,-.65);
  \coordinate (d) at (1.45,0);
  \coordinate (e) at (2.6,.65);
  \coordinate (f) at (2.6,-.65);
  \draw[egedge] (a)--(b)--(c)--cycle (d)--(e)--(f)--cycle;
  \draw[egmatch] (e)--(f);
}
\newcommand{\egfour}{%
  \coordinate (p) at (0,.78);
  \coordinate (q) at (0,-.78);
  \draw[egedge] (a)--(p)--(d)--(q)--cycle;
}
\newcommand{\egpath}{%
  \coordinate (p) at (-.48,0);
  \coordinate (q) at (.48,0);
  \draw[egedge] (a)--(p)--(q)--(d);
}
\newcommand{\egleaves}{%
  \coordinate (x) at (-3.35,1.12);
  \coordinate (y) at (-3.35,-1.12);
  \draw[egmatch] (b)--(x) (c)--(y);
}
\newcommand{\egvertices}[1]{%
  \foreach \v in {a,b,c,d,e,f,#1}{\node[egvertex] at (\v) {};}}
\newcommand{\egbounds}{\path[use as bounding box] (-3.55,-1.31) rectangle (2.8,1.31);}
\begin{minipage}[t]{.39\linewidth}
\centering
\begin{tikzpicture}[x=.56cm,y=.67cm]
  \egbounds
  \egtriangles
  \egfour
  \draw[egmatch] (b)--(c) (a)--(p) (d)--(q);
  \egvertices{p,q}
\end{tikzpicture}\\[-1pt]
$G_1$\\
{\small $\mat=4,\quad\reg=4$}
\end{minipage}\hspace{.06\linewidth}%
\begin{minipage}[t]{.39\linewidth}
\centering
\begin{tikzpicture}[x=.56cm,y=.67cm]
  \egbounds
  \egtriangles
  \egpath
  \draw[egmatch] (b)--(c) (a)--(p) (d)--(q);
  \egvertices{p,q}
\end{tikzpicture}\\[-1pt]
$G_2$\\
{\small $\mat=4,\quad\reg=5$}
\end{minipage}

\medskip
\begin{minipage}[t]{.32\linewidth}
\centering
\begin{tikzpicture}[x=.56cm,y=.67cm]
  \egbounds
  \egtriangles
  \egpath
  \egleaves
  \draw[egmatch] (a)--(p) (d)--(q);
  \egvertices{p,q,x,y}
\end{tikzpicture}\\[-1pt]
$H_1$\\
{\small $\mat=5,\quad\reg=5$}
\end{minipage}\hfill
\begin{minipage}[t]{.32\linewidth}
\centering
\begin{tikzpicture}[x=.56cm,y=.67cm]
  \egbounds
  \egtriangles
  \egfour
  \egleaves
  \draw[egmatch] (a)--(p) (d)--(q);
  \egvertices{p,q,x,y}
\end{tikzpicture}\\[-1pt]
$H_2$\\
{\small $\mat=5,\quad\reg=5$}
\end{minipage}\hfill
\begin{minipage}[t]{.32\linewidth}
\centering
\begin{tikzpicture}[x=.56cm,y=.67cm]
  \egbounds
  \egtriangles
  \coordinate (p) at (-.83,.76);
  \coordinate (q) at (0,1.05);
  \coordinate (r) at (.83,.76);
  \coordinate (w) at (0,-.76);
  \draw[egedge] (a)--(p)--(q)--(r)--(d)--(w)--cycle;
  \draw[egmatch] (b)--(c) (a)--(w) (p)--(q) (r)--(d);
  \egvertices{p,q,r,w}
\end{tikzpicture}\\[-1pt]
$H_3$\\
{\small $\mat=5,\quad\reg=6$}
\end{minipage}
\endgroup
\caption{Graphs with perfect matchings and nonnormal Rees algebras.
Here $\mat=\mat(G)$ and $\reg=\reg\R(G)$.}
\label{fig:equality}
\end{figure}

The graphs $G_1$ and $G_2$ show that the existence of a perfect
matching is not sufficient for equality, while normality is not
necessary. One might expect the distance between disjoint odd cycles
to govern equality. However, in $H_1$ the two triangles are at
distance three and equality holds, whereas in $H_3$ they are at
distance two and equality fails. Moreover, $H_2$ and $H_3$ have
the same order, size, matching number, and distance between their
odd cycles, but their Rees algebras have different regularities.

These examples illustrate the difficulty of characterizing equality
even among connected Tutte--Berge graphs.

\section*{Acknowledgments}
Tran Quang Hoa is supported by University of Education, Hue University under grant number NCTB-T.27-TN.101.01.

\end{document}